\documentclass[11pt,a4paper]{amsart}
\usepackage[margin=3cm]{geometry}
\usepackage{amssymb,microtype}
\usepackage[hidelinks]{hyperref}
\hypersetup{
  pdftitle={A selection criterion for Daugavet renormings},
  pdfauthor={Samir Hamad}
}

\newtheorem{theorem}{Theorem}[section]
\newtheorem{lemma}[theorem]{Lemma}
\newtheorem{corollary}[theorem]{Corollary}

\newcommand{\K}{\mathbb K}
\newcommand{\T}{\mathbb T}
\newcommand{\eps}{\varepsilon}
\newcommand{\Id}{\mathrm{Id}}
\newcommand{\one}{\ell_1}
\newcommand{\ball}{B_p}
\newcommand{\caconv}{\overline{\operatorname{aconv}}}
\DeclareMathOperator{\conv}{conv}
\DeclareMathOperator{\diam}{diam}
\DeclareMathOperator{\osc}{osc}
\renewcommand{\Re}{\operatorname{Re}}
\begin{document}

\title{A selection criterion for Daugavet renormings}
\author{Samir Hamad}
\address{Mathematisches Seminar, Christian-Albrechts-Universit\"at zu Kiel,
Germany}
\email{hamad@math.uni-kiel.de}
\date{20 December 2026}

\begin{abstract}
We show that a separable Banach space $X$ admits an equivalent norm
with the Daugavet property if and only if there is a nonempty bounded
convex set $A\subset X$ with the following property. For every sequence
$(S_n)$ of slices of $A$, one can choose $a_n\in S_n$ so that $(a_n)$
is equivalent to the unit vector basis of $\ell_1$. We also give a
characterization in terms of the oscillation of a single functional
on countably many relatively weakly open sets. In particular, if a
subspace of a separable Banach space admits a Daugavet renorming,
then so does the ambient space.
\end{abstract}

\maketitle

\section{Introduction}

We consider nonzero Banach spaces over $\K=\mathbb R$ or $\mathbb C$.
Write $\T=\{\lambda\in\K:|\lambda|=1\}$. A Banach space $X$ has the
\emph{Daugavet property} if
\[
 \|\Id+T\|=1+\|T\|
\]
for every rank-one operator $T:X\to X$. A slice of a nonempty bounded
set $A\subset X$ is a nonempty set
$\{a\in A:\Re f(a)>\alpha\}$ with $f\in X^*$ and $\alpha\in\mathbb R$.
We write $\osc_U f=\diam f(U)$.

Every Banach space with the Daugavet property contains an isomorphic
copy of $\one$, and no such space embeds isomorphically into a Banach
space with an unconditional basis \cite{KSSW}. The preprint
\cite[Theorem~1.1 and the preceding discussion]{Hexagon} proposes
a proof that a Banach space fails the Radon--Nikod\'ym property
if and only if it admits an equivalent norm with the slice diameter
two property. A space that fails the Radon--Nikod\'ym property need
not admit a Daugavet renorming, even if it contains an isomorphic
copy of $\one$. Indeed, $\one\oplus_1 c_0$ contains $c_0$ and has an
unconditional basis. An example of L\~oo and Perreau
\cite[Theorem~1.3]{LP} shows that failure of slicely countable
determination is also insufficient.

Our criterion concerns the choice of a sequence equivalent to the
unit vector basis of $\one$, with each term in a prescribed slice
of a fixed bounded convex set. Conditions~(ii)--(iv) below refer
to the original norm.

\begin{theorem}\label{main}
Let $X$ be a separable Banach space. The following assertions are equivalent.
\begin{enumerate}
\item[(i)] $X$ admits an equivalent norm with the Daugavet property.
\item[(ii)] There is a nonempty bounded convex set $A\subset X$ such
that for every sequence $(S_n)$ of slices of $A$ there are $a_n\in S_n$
and $c>0$ with
\begin{equation}\label{lower}
 \left\|\sum_{n=1}^m t_n a_n\right\|\ge c\sum_{n=1}^m |t_n|
 \qquad(m\ge1,\ t_1,\ldots,t_m\in\K).
\end{equation}
\item[(iii)] There are a nonempty bounded convex set $A\subset X$ and
$\delta>0$ such that for every sequence $(U_n)$ of nonempty relatively
weakly open subsets of $A$ there exists $f\in B_{X^*}$ with
\[
 \osc_{U_n} f\ge\delta\qquad(n\ge1).
\]
\item[(iv)] There exist nonempty bounded sets $A\subset X$, $K\subset X^*$
and $\delta>0$ such that
\begin{equation}\label{rectangle}
 \diam\{f(a):a\in U,\ f\in V\}\ge\delta
\end{equation}
for every nonempty relatively weakly open $U\subset A$ and every
nonempty relatively weak$^*$ open $V\subset K$.
\end{enumerate}
\end{theorem}

In~(ii), the constant $c$ may be chosen independently of the
sequence of slices, as we show below. An equivalent formulation
of~(iii) is that there exists a nonempty bounded convex set $A\subset X$
for which no sequence $(U_n)$ of nonempty relatively weakly open
subsets of $A$ satisfies $\inf_n\osc_{U_n} f=0$ for every $f\in X^*$.

\begin{corollary}\label{up}
If a separable Banach space $X$ contains an isomorphic copy of a Banach
space with the Daugavet property, then $X$ admits an equivalent norm
with the Daugavet property.
\end{corollary}

\begin{proof}
Apply Theorem~\ref{main}(ii) to the space with the Daugavet property
and take the image of the resulting set $A$ under the isomorphic
embedding into $X$. Each slice of the image pulls back to a slice
of $A$, and the embedding preserves the lower estimate
\eqref{lower} up to a fixed positive factor.
\end{proof}

Corollary~\ref{up} answers \cite[Question~(8.4)]{KMRW} affirmatively
in the separable case. The result was known for subspaces isomorphic
to $C(K)$ with $K$ a nonempty perfect compact Hausdorff space
\cite[Remark~8.4.5 and Corollary~8.4.12]{KMRW}. The separability
assumption cannot be omitted \cite[Theorem~10.2]{Htensor}.

In particular, every separable Banach space containing an isomorphic
copy of $L_1[0,1]$ admits a Daugavet renorming, whether or not the
copy is complemented.

For direct sums, it was shown in \cite[Theorem~1.1]{Hpoor} that if
a separable Daugavet space $Y$ contains a complemented copy of
$\ell_1$, then $Y\oplus_1 E$ admits a Daugavet renorming for every
separable Banach space $E$. More precisely, a separable Daugavet
space $Y$ contains a complemented copy of $\ell_1$ if and only if,
for every separable Banach space $E$, the sum $Y\oplus_1 E$ is
isomorphic to a quotient of $Y$ with the Daugavet property
\cite[Theorem~5.1]{Hpoor}.

We prove Corollary~\ref{gap} at the end of Section~\ref{sec:consequences}.

\begin{corollary}\label{gap}
Let $X$ be separable and let $0<c\le 1$. Suppose that
\begin{equation}\label{ineq}
 \|\Id+T\|\ge \|T\|+c
 \qquad\text{for every rank-one operator }T:X\to X.
\end{equation}
Then $X$ admits an equivalent norm $q$ with the Daugavet property
such that
\[
 \|x\|\le q(x)\le c^{-1}\|x\|\qquad(x\in X).
\]
\end{corollary}

\section{From selections to oscillation}

By \cite[Lemma~2.2]{KSSW} and \cite[Theorem~3.1.5]{KMRW}, a Banach
space $X$ has the Daugavet property if and only if, for every
$x\in S_X$,
\begin{equation}\label{geometric}
 \sup_{w\in S}\|x+w\|=2
 \qquad\text{for every slice }S\text{ of }B_X.
\end{equation}

The following lemma is a standard consequence of this
geometric characterization.

\begin{lemma}[{\cite[Lemma~3.1.14]{KMRW}}]\label{orth}
If $X$ has the Daugavet property, then for every finite-dimensional
subspace $F\subset X$, every slice $S$ of $B_X$ and every
$0<\eta<1$, there exists $w\in S$ such that
\[
 \|v+t w\|\ge(1-\eta)(\|v\|+|t|)
 \qquad(v\in F,\ t\in\K).
\]
\end{lemma}

\begin{lemma}[{Bourgain's lemma,
\cite[Lemma~2.6.19 and Remark~2.6.20]{KMRW}}]\label{bourgain}
Every nonempty relatively weakly open subset of a bounded convex
set $A$ contains a convex combination of slices of $A$.
\end{lemma}

\begin{proof}[Proof of Theorem~\ref{main}, (i) $\Rightarrow$ (ii)
$\Rightarrow$ (iii) $\Rightarrow$ (iv)]
Assume~(i) and let $A$ be the unit ball of the equivalent norm.
Fix a sequence $(S_n)$ of slices of $A$ and choose $0<\eta_n<1$
such that $\prod_n(1-\eta_n)>0$. For each $n$, apply
Lemma~\ref{orth} in the new norm to $S_n$ and the span of the
previously chosen vectors. Iterating the estimate in the lemma
gives \eqref{lower} in the new norm with constant
$\prod_n(1-\eta_n)$. Equivalence of the norms gives \eqref{lower}
in the original norm with a fixed positive constant.

Assume~(ii). We first show that $c$ can be chosen independently
of the sequence of slices. Otherwise, for each $k\ge1$ there would
be a sequence of slices of $A$ for which no selection satisfies
\eqref{lower} with $c=1/k$. Interleave these sequences into a single
sequence, preserving the order within each of them. By~(ii), the
resulting sequence admits a selection satisfying \eqref{lower}
with some $c>0$. Restricting this selection to the $k$th sequence
with $1/k<c$ gives a contradiction. Fix such a uniform constant
$c>0$.

Given $(U_n)$ as in (iii), use Lemma~\ref{bourgain} to choose,
for each $n\ge1$, slices $S_{n,1},\ldots,S_{n,k_n}$ of $A$ and
positive coefficients $\lambda_{n,1},\ldots,\lambda_{n,k_n}$
with $\sum_{j=1}^{k_n}\lambda_{n,j}=1$ such that
\[
 \sum_{j=1}^{k_n}\lambda_{n,j}S_{n,j}\subset U_n.
\]
For each $n$ in turn, list the block $(S_{n,j})_{j=1}^{k_n}$
twice. Apply~(ii) to the resulting sequence, denoting the points
chosen from the two copies of $S_{n,j}$ by $a_{n,j}^+$ and
$a_{n,j}^-$, respectively. The entire sequence of chosen points
satisfies \eqref{lower} with constant $c$. Define
\[
 u_n^\pm=\sum_{j=1}^{k_n}\lambda_{n,j}a_{n,j}^\pm\in U_n.
\]
For every $m\ge1$ and every choice of scalars
$t_1^+,t_1^-,\ldots,t_m^+,t_m^-\in\K$, we have
\begin{align*}
 \left\|\sum_{n=1}^m(t_n^+u_n^++t_n^-u_n^-)\right\|
 &=\left\|\sum_{n=1}^m\sum_{j=1}^{k_n}
 \lambda_{n,j}(t_n^+a_{n,j}^++t_n^-a_{n,j}^-)\right\|\\
 &\ge c\sum_{n=1}^m\sum_{j=1}^{k_n}
 \lambda_{n,j}(|t_n^+|+|t_n^-|)\\
 &=c\sum_{n=1}^m(|t_n^+|+|t_n^-|).
\end{align*}
Consequently, the vectors $u_n^+,u_n^-$, $n\ge1$, are linearly
independent, and the linear functional defined on their span by
$f(u_n^\pm)=\pm c$ has norm at most one.
By the Hahn--Banach theorem, $f$ extends to a functional in
$B_{X^*}$. Since $u_n^+,u_n^-\in U_n$, we obtain
\[
 \osc_{U_n}f\ge |f(u_n^+)-f(u_n^-)|=2c
 \qquad(n\ge1).
\]
This proves (iii) with $\delta=2c$.

Assume~(iii) and fix $A$ and $\delta$ as in that condition.
Let $\mathcal V$ consist of all relatively weak$^*$ open subsets
$V$ of $B_{X^*}$ for which there is a sequence $(W_j)$ of nonempty
relatively weakly open subsets of $A$ such that each $f\in V$
satisfies $\osc_{W_j}f<\delta$ for some $j$.

Since $X$ is separable, $B_{X^*}$ is compact and metrizable in the
weak$^*$ topology and hence has a countable base. Thus countably
many members of $\mathcal V$ cover $\bigcup\mathcal V$. Combining
the corresponding sequences, we obtain a countable family
$\mathcal W$ of nonempty relatively weakly open subsets of $A$
such that each $f\in\bigcup\mathcal V$ satisfies $\osc_W f<\delta$
for some $W\in\mathcal W$. By~(iii), the set
$K=B_{X^*}\setminus\bigcup\mathcal V$ is nonempty.

Let $U$ be a nonempty relatively weakly open subset of $A$ and let
$V$ be a relatively weak$^*$ open subset of $B_{X^*}$ meeting $K$.
Then $V\notin\mathcal V$. Applying the definition of $\mathcal V$
to the family $\mathcal W\cup\{U\}$, we obtain an $f\in V$ such
that $\osc_W f\ge\delta$ for every $W$ in this family. The
inequalities for $W\in\mathcal W$ imply that $f\in K$, and the
inequality for $U$ gives \eqref{rectangle} on $U\times(V\cap K)$.
This proves~(iv).
\end{proof}

\section{A norm obtained from the dual pairing}

We use $p$ for an auxiliary equivalent norm and $p^*$ for its dual norm.

\begin{lemma}\label{gain}
Suppose that Theorem~\ref{main}(iv) holds. Then there exist an
equivalent norm $p$ on $X$ and a bounded convex set $C\subset X$
containing zero such that, for every $v\in X$ and every nonempty
relatively weakly open subset $U$ of $C$, there is a $w\in U$
satisfying
\begin{equation}\label{gainineq}
 p(v+w)>p(v)+2.
\end{equation}
\end{lemma}

\begin{proof}
Let $A$, $K$ and $\delta$ be as in Theorem~\ref{main}(iv).
Since $A$ and $K$ are bounded, the set of scalar values
$\{f(a):a\in A,\ f\in K\}$ is bounded. Cover it by finitely many
sets $Q_1,\ldots,Q_N\subset\K$ of diameter less than $\delta/100$.
Starting with $R_0=A\times K$, construct a decreasing sequence
$R_0\supseteq R_1\supseteq\cdots\supseteq R_N$ of rectangles,
each the product of a nonempty relatively weakly open subset of $A$
and a nonempty relatively weak$^*$ open subset of $K$.
At step $j$, suppose that we can find a nonempty relatively weakly
open subset $U$ of $A$ and a nonempty relatively weak$^*$ open
subset $V$ of $K$ such that
\[
 U\times V\subseteq R_{j-1}
 \quad\text{and}\quad
 \{f(a):a\in U,\ f\in V\}\cap Q_j=\varnothing.
\]
In this case, choose such $U$ and $V$ and set $R_j=U\times V$.
Otherwise, set
$R_j=R_{j-1}$. In the first case, no scalar value on $R_j$
belongs to $Q_j$. In the second case, every rectangle
$U\times V\subseteq R_j$ with $U$ nonempty and relatively weakly
open in $A$ and $V$ nonempty and relatively weak$^*$ open in $K$
contains a pair $(a,f)$ with $f(a)\in Q_j$.
In either case, the corresponding property persists upon passing
from $R_j$ to $R_N$. Consequently, for each $j=1,\ldots,N$, either
$Q_j$ is disjoint from the set of scalar values on $R_N$, or
every rectangle $U\times V\subseteq R_N$ with $U$ nonempty and
relatively weakly open in $A$ and $V$ nonempty and relatively
weak$^*$ open in $K$ contains a pair $(a,f)$ with $f(a)\in Q_j$.

Write $A_0\times K_0=R_N$ for the final rectangle.
By \eqref{rectangle}, we have
\[
 \diam\{f(a):a\in A_0,\ f\in K_0\}\ge\delta.
\]
We may therefore choose $a_b,a_d\in A_0$ and $f_b,f_d\in K_0$
so that the scalars
\[
 b=f_b(a_b),\qquad d=f_d(a_d)
\]
satisfy $|b-d|>\delta/2$.
Choose covering sets $Q_{j_b}$ and $Q_{j_d}$ containing
$b$ and $d$, respectively.
By construction, for every nonempty relatively weakly open subset
$U$ of $A_0$ and every nonempty relatively weak$^*$ open subset
$V$ of $K_0$, there exist
$(a,f),(a',f')\in U\times V$ such that
\[
 f(a)\in Q_{j_b},\qquad f'(a')\in Q_{j_d}.
\]
Since each covering set has diameter less than $\delta/100$,
it follows that
\[
 |f(a)-b|<\delta/100,\qquad
 |f'(a')-d|<\delta/100.
\]
Set
\[
 D=\conv(A_0-A_0),\qquad H_0=(b-d)^{-1}K_0.
\]
We claim that for every nonempty relatively weakly open subset
$U$ of $D$, every nonempty relatively weak$^*$ open subset $V$
of $H_0$ and every $\sigma\in\{1,-1\}$, there are $w\in U$ and
$h\in V$ with
\begin{equation}\label{sign}
 |h(w)-\sigma|<1/20.
\end{equation}
To show this, first fix a point
\[
 w_0=\sum_{i=1}^k\alpha_i(a_i-a_i')\in U,
 \qquad a_i,a_i'\in A_0,\quad
 \alpha_i\ge0,\quad \sum_{i=1}^k\alpha_i=1.
\]
Since $U$ is relatively weakly open in $D$ and addition and scalar
multiplication are weakly continuous, there exist relatively
weakly open neighbourhoods $W_i$ of $a_i$ and $W_i'$ of $a_i'$
in $A_0$ such that
\[
 \sum_{i=1}^k\alpha_i(x_i-x_i')\in U
 \qquad
 (x_i\in W_i,\ x_i'\in W_i',\ i=1,\ldots,k).
\]

For every nonempty relatively weakly open subset $W$ of $A_0$
and every $\xi\in\{b,d\}$, define
\[
 E_\xi(W)=
 \{f\in K_0:\exists a\in W,\ |f(a)-\xi|<\delta/100\}.
\]
The set $E_\xi(W)$ is relatively weak$^*$ open in $K_0$,
since
\[
 E_\xi(W)=
 \bigcup_{a\in W}
 \{f\in K_0:|f(a)-\xi|<\delta/100\}.
\]
Moreover, it is weak$^*$ dense in $K_0$. Indeed, for every nonempty
relatively weak$^*$ open subset $V_0$ of $K_0$, the preceding
construction applied to the rectangle $W\times V_0$
gives a pair $(a,f)\in W\times V_0$ satisfying
$|f(a)-\xi|<\delta/100$. Thus
$V_0\cap E_\xi(W)\ne\varnothing$.

Recall that $H_0=(b-d)^{-1}K_0$ and that $V$ is a nonempty
relatively weak$^*$ open subset of $H_0$. Since multiplication
by the nonzero scalar $b-d$ is a weak$^*$ homeomorphism,
$(b-d)V$ is a nonempty relatively weak$^*$ open subset of $K_0$.

First suppose that $\sigma=1$. Since each of the sets
$E_b(W_i)$ and $E_d(W_i')$ is relatively weak$^*$ open
and weak$^*$ dense in $K_0$, their finite intersection is
weak$^*$ dense in $K_0$.
We may therefore choose
\[
 f\in (b-d)V\cap
 \bigcap_{i=1}^k\bigl(E_b(W_i)\cap E_d(W_i')\bigr).
\]
By the definition of these sets, for each $i=1,\ldots,k$
there exist $x_i\in W_i$ and $x_i'\in W_i'$ such that
\[
 |f(x_i)-b|<\frac{\delta}{100},
 \qquad
 |f(x_i')-d|<\frac{\delta}{100}.
\]
Set
\[
 w=\sum_{i=1}^k\alpha_i(x_i-x_i'),
 \qquad h=\frac{f}{b-d}.
\]
By the choice of the neighbourhoods $W_i$ and $W_i'$, we have
$w\in U$. Moreover, $f\in(b-d)V$ implies $h\in V$.
Using $\sum_{i=1}^k\alpha_i=1$, we obtain
\begin{align*}
 |h(w)-1|
 &=\frac{1}{|b-d|}
 \left|\sum_{i=1}^k\alpha_i
 \bigl(f(x_i)-f(x_i')-(b-d)\bigr)\right|\\
 &\le\frac{1}{|b-d|}
 \sum_{i=1}^k\alpha_i
 \bigl(|f(x_i)-b|+|f(x_i')-d|\bigr)\\
 &<\frac{2\delta}{100|b-d|}
 <\frac{1}{20},
\end{align*}
where the last inequality follows from $|b-d|>\delta/2$.

Now suppose that $\sigma=-1$. In this case choose
\[
 f\in (b-d)V\cap
 \bigcap_{i=1}^k\bigl(E_d(W_i)\cap E_b(W_i')\bigr).
\]
For each $i=1,\ldots,k$, choose $x_i\in W_i$ and $x_i'\in W_i'$
such that
\[
 |f(x_i)-d|<\frac{\delta}{100},
 \qquad
 |f(x_i')-b|<\frac{\delta}{100}.
\]
Defining $w$ and $h$ as above, we again have $w\in U$ and $h\in V$,
and
\begin{align*}
 |h(w)+1|
 &\le\frac{1}{|b-d|}
 \sum_{i=1}^k\alpha_i
 \bigl(|f(x_i)-d|+|f(x_i')-b|\bigr)\\
 &<\frac{2\delta}{100|b-d|}
 <\frac{1}{20}.
\end{align*}
This proves \eqref{sign} for both choices of $\sigma$.

Put $H=H_0$ in the real case and $H=H_0+\mathrm i H_0$ in the complex
case. For every $\theta\in\T$, every nonempty relatively weak$^*$
open subset $V$ of $H$ and every nonempty relatively weakly open
subset $U$ of $D$, there exist $h\in V$ and $w\in U$ with
\begin{equation}\label{phases}
 \Re(\theta h(w))>4/5.
\end{equation}
In the real case, take $\sigma=\theta$ in \eqref{sign}. In the
complex case, choose nonempty relatively weak$^*$ open subsets
$V_1,V_2$ of $H_0$ with $V_1+\mathrm i V_2\subset V$.
Choose signs $\sigma_1,\sigma_2$ with
$\Re(\theta(\sigma_1+\mathrm i\sigma_2))\ge1$. For $j=1,2$, the set
of all $w\in D$ for which there exists $h_j\in V_j$ satisfying
$|h_j(w)-\sigma_j|<1/20$ is relatively weakly open in $D$ and,
by \eqref{sign}, weakly dense in $D$. Choose $w\in U$ in the
intersection of these two sets. For the corresponding $h_1$ and
$h_2$, the functional $h=h_1+\mathrm i h_2$ belongs to $V$ and
satisfies \eqref{phases}.

Let $C=4D$ and choose $\tau>0$ so that
$\tau\sup_{w\in C}\|w\|\le1/2$. Define
\[
 p(x)=\sup_{h\in H}|h(x)|+\tau\|x\|.
\]
Since $H$ is bounded, $p$ is an equivalent norm on $X$.
Fix $v\in X$ and choose
$\theta\in\T$ and a nonempty relatively weak$^*$ open subset $V$
of $H$ such that
$\Re(\theta h(v))>\sup_{g\in H}|g(v)|-1/4$ for every $h\in V$.
Given a nonempty relatively weakly open subset $U$ of $C$,
apply \eqref{phases} to $V$ and $U/4$ to obtain $h\in V$ and $w_0\in U/4$
such that
\[
 \Re(\theta h(w_0))>\frac45.
\]
Set $w=4w_0\in U$. By linearity,
\[
 \Re(\theta h(w))>\frac{16}{5}.
\]
Moreover, since $h\in V$,
\[
 \Re(\theta h(v))>\sup_{g\in H}|g(v)|-\frac14.
\]
Using the definition of $p$, the triangle inequality and
$\tau\|w\|\le1/2$, we obtain
\begin{align*}
 p(v+w)
 &=\sup_{g\in H}|g(v+w)|+\tau\|v+w\|\\
 &\ge\Re(\theta h(v+w))+\tau\|v\|-\tau\|w\|\\
 &=\Re(\theta h(v))+\Re(\theta h(w))
   +\tau\|v\|-\tau\|w\|\\
 &>\sup_{g\in H}|g(v)|-\frac14+\frac{16}{5}
   +\tau\|v\|-\frac12\\
 &=p(v)+\frac{49}{20}\\
 &>p(v)+2.
\end{align*}
This completes the proof.
\end{proof}

\begin{lemma}\label{list}
Let $p$ and $C$ be as in Lemma~\ref{gain}. For a finite-dimensional
subspace $F\subset X$ and $0<\eta<1$, put
\[
 E(F,\eta)=\{w\in C:p(v+t w)\ge(1-\eta)(p(v)+2|t|)
       \text{ for all }v\in F,\ t\in\K\}.
\]
Given $y\in C$ and a relatively weak neighbourhood $U$ of $y$ in $C$,
we have $y\in\overline{\conv}(U\cap E(F,\eta))$, where the closure
is taken in norm.
\end{lemma}

\begin{proof}
For each $a\in F$, the set of all $w\in C$ satisfying
$p(a+w)>p(a)+2$ is relatively weakly open in $C$ by the weak
lower semicontinuity of $p$ and weakly dense in $C$ by
\eqref{gainineq}.

We shall show that $E(F,\eta)$ contains a relatively weakly open
and weakly dense subset of $C$. Consider
\[
 L=\{(v,t)\in F\times\K:p(v)+2|t|=1\}.
\]

Fix $(v,t)\in L$ with $t\ne0$. Since $v/t\in F$, the set
\[
 G_{v,t}=\{w\in C:p(v/t+w)>p(v/t)+2\}
\]
is relatively weakly open and weakly dense in $C$. For every
$w\in G_{v,t}$, we have
\[
 p(v+tw)=|t|p(v/t+w)>p(v)+2|t|=1.
\]
If $(v,t)\in L$ and $t=0$, then $p(v)=1$, so that
$p(v+tw)=1$ for every $w\in C$. In this case, set
$G_{v,0}=C$.

We now use the finite dimensionality of $F$ to obtain
a simultaneous estimate for all pairs in $L$.
Set $M=\sup_{w\in C}p(w)$. Since $C$ is bounded and
\eqref{gainineq} holds, we have $0<M<\infty$.
The set $L$ is compact with respect to the metric
\[
 d((v,t),(v',t'))=p(v-v')+M|t-t'|,
\]
because it is closed and bounded in the finite-dimensional
space $F\times\K$ and this metric is induced by a norm on
$F\times\K$. Thus there exist $(v_1,t_1),\ldots,(v_k,t_k)\in L$
such that for every $(v,t)\in L$ there is some
$i\in\{1,\ldots,k\}$ with
\[
 p(v-v_i)+M|t-t_i|<\eta/2.
\]
Define
\[
 G=\bigcap_{i=1}^k G_{v_i,t_i}.
\]
As a finite intersection of relatively weakly open and weakly
dense subsets of $C$, the set $G$ is relatively weakly open
and weakly dense in $C$. Moreover,
\[
 p(v_i+t_iw)\ge1
 \qquad(w\in G,\ i=1,\ldots,k).
\]

We claim that $G\subseteq E(F,\eta)$. Fix $w\in G$ and
$(v,t)\in L$, and choose $i$ as above. By the triangle inequality,
\begin{align*}
 p(v+tw)
 &\ge p(v_i+t_iw)-p(v-v_i)-|t-t_i|p(w)\\
 &\ge 1-p(v-v_i)-M|t-t_i|\\
 &>1-\eta/2\\
 &>1-\eta.
\end{align*}
For arbitrary $(v,t)\in F\times\K$ with $(v,t)\ne(0,0)$,
write $r=p(v)+2|t|>0$. Since $(v/r,t/r)\in L$,
the preceding estimate gives
\[
 p(v+tw)=r\,p(v/r+(t/r)w)
 \ge(1-\eta)(p(v)+2|t|).
\]
The inequality also holds for $(v,t)=(0,0)$. Hence
$w\in E(F,\eta)$, proving the claim.

Finally, let $y\in C$ and let $U$ be a relatively weak
neighbourhood of $y$ in $C$. Since $G$ is weakly dense in $C$,
every relatively weak neighbourhood of $y$ in $C$ meets $U\cap G$.
Consequently,
\[
 y\in\overline{U\cap G}^{\,w}
 \subseteq\overline{U\cap E(F,\eta)}^{\,w}
 \subseteq\overline{\conv(U\cap E(F,\eta))}^{\,w}.
\]
By the Hahn--Banach separation theorem, the weak closure of
a convex subset of $X$ coincides with its norm closure.
We conclude that
\[
 y\in\overline{\conv}(U\cap E(F,\eta)),
\]
where the closure is taken in norm.
\end{proof}

\section{Construction of the unit ball}

Let $p$ and $C$ be as in Lemma~\ref{gain}, and write
$\ball=\{x\in X:p(x)\le1\}$. As usual, $\caconv$ denotes the
norm-closed absolutely convex hull. We shall construct a unit
ball by successively enlarging a finite set
\[
 G\subseteq \ball+C
 =\{u+y:u\in\ball,\ y\in C\}.
\]
At each stage we consider the set
$B_0=\caconv(\ball\cup G)$. Since $\ball+C$ is bounded with
respect to $p$, the sets $B_0$ are uniformly bounded, independently
of $G$.

In the construction below, we start with $G=\varnothing$.
Whenever we adjoin a point $z$ to $G$, we fix a representation
$z=u+y$ with $u\in\ball$ and $y\in C$. In particular, we may
write any $u\in\ball$ as $u+0$ because $0\in C$. The next lemma
shows how to enlarge $G$ once it is nonempty.

\begin{lemma}\label{step}
Let $G$ be a nonempty finite subset of $\ball+C$ and let
$\mathcal H$ be a finite set of functionals in $X^*$ such that
\[
 p^*(h)\le1\quad(h\in\mathcal H),\qquad
 |h(g)|<1\quad(h\in\mathcal H,\ g\in G).
\]
Write
\[
 B_0=\caconv(\ball\cup G),
\]
and let $q_0$ be the equivalent norm whose unit ball is $B_0$.
Let $z\in G$ and fix a representation $z=u+y$ with $u\in\ball$
and $y\in C$. Given $x\in X$ and $0<\eps<1$, one can choose a
nonempty finite index set $I$, points $z_\ell\in\ball+C$ and
functionals $h_\ell\in X^*$, $\ell\in I$, with the following
properties. If we set
\[
 G'=G\cup\{z_\ell:\ell\in I\},\qquad
 \mathcal H'=\mathcal H\cup\{h_\ell:\ell\in I\},
\]
then
\[
 p^*(h)\le1\quad(h\in\mathcal H'),\qquad
 |h(g)|<1\quad(h\in\mathcal H',\ g\in G').
\]
Moreover, the following conditions hold.
\begin{enumerate}
\item There is a convex combination of the $z_\ell$ whose
$p$-distance from $z$ is less than $\eps$.
\item For every $\ell$,
\[
 \Re h_\ell(x+z_\ell)=\frac{q_0(x)+1}{1+\eps}.
\]
\end{enumerate}
\end{lemma}

\begin{proof}
Since $G$ is finite, $B_0$ is bounded with respect to $p$.
It is also norm-closed and absolutely convex, and it contains
$\ball$. Its Minkowski functional is therefore an equivalent
norm $q_0$ on $X$ with unit ball $B_0$.

By the Hahn--Banach theorem, choose $f\in X^*$ such that
\[
 \sup_{a\in B_0}|f(a)|\le1,\qquad f(x)=q_0(x).
\]
Since $\ball\subseteq B_0$, it follows that $p^*(f)\le1$. In
particular, $|f(u)|\le1$. Set
\[
 t=1-f(u),\qquad M=\sup_{w\in C}p(w).
\]
Then $|t|\le2$, and $M$ is finite by the boundedness of $C$.

Choose a positive integer $D$ such that
\[
 \frac{2M+2}{D}<\frac{\eps}{4}.
\]
Next choose $0<\eta<1$ so small that
\[
 (1-\eta)^{-D}<1+\frac{\eps}{2}.
\]
Finally, since $\mathcal H$ is finite and $|h(z)|<1$ for every
$h\in\mathcal H$, choose $0<\rho<\eps/4$ such that
\[
 |h(z)|+\rho<1\qquad(h\in\mathcal H).
\]

We shall construct points of $C$ and functionals in $X^*$
using a finite rooted tree of depth $D$. A node $s$ at depth
$j$ is a sequence $(i_1,\ldots,i_j)$ of positive integers,
and we write $|s|=j$. The root is the empty sequence
$\varnothing$. If $s$ is a node at depth less than $D$, its
children will be denoted by $si=(i_1,\ldots,i_j,i)$ for
$i=1,\ldots,k_s$, where the positive integer $k_s$ will be
determined during the construction. Each node $s$ carries a
functional $f_s\in X^*$, and each non-root node also carries a
point $w_s\in C$ and a positive weight $\lambda_s$. Set
$f_\varnothing=f$.

We construct the tree in order of increasing depth. At each depth
we order the nodes arbitrarily and construct all the children of
one node before proceeding to the next. Let $s$ be a node with
$|s|<D$. Set
\[
 F_s=\operatorname{span}
 \bigl(\{x,u,y\}\cup G\cup
       \{w_a:w_a\text{ has already been chosen}\}\bigr).
\]
Only finitely many points have been chosen so far, so $F_s$ is
finite-dimensional. In particular, $F_s$ contains the points
chosen for the children of all nodes preceding $s$ at the same
depth.

Let $\mathcal F_s$ be the finite set of all functionals
$f_a$ that have already been defined, including $f_s$, and
put
\[
 U_s=\bigl\{w\in C:
 |k(w-y)|<\rho\text{ for every }
 k\in\mathcal H\cup\mathcal F_s\bigr\}.
\]
This is a nonempty relatively weakly open neighbourhood of
$y$ in $C$. Applying Lemma~\ref{list} to $F_s$, $\eta$,
$y$ and $U_s$, we obtain
\[
 y\in\overline{\conv}\bigl(U_s\cap E(F_s,\eta)\bigr).
\]
Consequently, there exist a positive integer $k_s$, points
$w_{s1},\ldots,w_{sk_s}\in U_s\cap E(F_s,\eta)$ and positive
weights $\lambda_{s1},\ldots,\lambda_{sk_s}$ with
$\sum_{i=1}^{k_s}\lambda_{si}=1$ such that
\begin{equation}\label{constant}
 p\left(\sum_{i=1}^{k_s}\lambda_{si}w_{si}-y\right)<\rho.
\end{equation}

For each $i=1,\ldots,k_s$, we now construct the functional
$f_{si}$. Since $w_{si}\in E(F_s,\eta)$, we have
\[
 p(v+bw_{si})\ge(1-\eta)(p(v)+2|b|)
 \qquad(v\in F_s,\ b\in\K).
\]
In particular, $v+bw_{si}=0$ implies $v=0$ and $b=0$.
Hence every element of $F_s+\K w_{si}$ has a unique
representation of this form. We may thus define a linear
functional $\varphi_{si}$ on $F_s+\K w_{si}$ by
\[
 \varphi_{si}(v+bw_{si})=f_s(v)+bt
 \qquad(v\in F_s,\ b\in\K).
\]
Using $|t|\le2$, we obtain
\begin{align*}
 |\varphi_{si}(v+bw_{si})|
 &\le p^*(f_s)p(v)+2|b|\\
 &\le\max\{p^*(f_s),1\}(p(v)+2|b|)\\
 &\le(1-\eta)^{-1}
       \max\{p^*(f_s),1\}\,p(v+bw_{si}).
\end{align*}
By the Hahn--Banach theorem, $\varphi_{si}$ extends to a
functional $f_{si}\in X^*$ satisfying
\[
 f_{si}|_{F_s}=f_s|_{F_s},\qquad f_{si}(w_{si})=t,
 \qquad
 p^*(f_{si})\le(1-\eta)^{-1}\max\{p^*(f_s),1\}.
\]
Repeating this procedure at each node of depth less than $D$
completes the construction.

We record two consequences. First,
since $p^*(f_\varnothing)=p^*(f)\le1$, induction on the depth
of the nodes gives
\[
 p^*(f_s)\le(1-\eta)^{-|s|}
 \le(1-\eta)^{-D}<1+\frac{\eps}{2}<2
 \qquad\text{for every node }s.
\]
Second, at every extension the subspace $F_s$ contains
$x,u,y$, all of $G$ and all the previously chosen points
$w_a$. Therefore, along any path from the root, the values
of the functionals on these vectors are preserved by all
subsequent extensions. In particular,
\[
 f_s(v)=f(v)\qquad
 (v\in\{x,u,y\}\cup G)
\]
for every node $s$. If $a$ is a non-root node on the path
from the root to $s$, then $f_a(w_a)=t$ by construction,
and every subsequent extension along that path preserves
this value. Thus $f_s(w_a)=t$.

Denote the set of leaves (the nodes of depth $D$) by
$\mathcal L$. For a leaf $\ell=(i_1,\ldots,i_D)\in\mathcal L$,
let $\ell|j=(i_1,\ldots,i_j)$ be its ancestor at depth $j$,
where $\ell|0=\varnothing$, and write
$w_{\ell,j}=w_{\ell|j}$ for $j=1,\ldots,D$. Define
\[
 z_\ell=u+\frac1D\sum_{j=1}^D w_{\ell,j},
 \qquad
 h_\ell=\frac{f_\ell}{1+\eps}
 \qquad(\ell\in\mathcal L).
\]
For each $\ell\in\mathcal L$, the points $w_{\ell,1},\ldots,w_{\ell,D}$
belong to $C$, so their arithmetic mean belongs to $C$ by convexity.
Thus $z_\ell\in\ball+C$ since $u\in\ball$. We take $I=\mathcal L$
in the statement of the lemma.

We first verify condition (1). For each node $s$, define
$\mu_s$ to be the product of the weights associated with
the non-root nodes on the path from the root to $s$.
In particular, $\mu_\varnothing=1$, and
$\mu_{si}=\mu_s\lambda_{si}$ for each child $si$ of $s$.
Since $\sum_{i=1}^{k_s}\lambda_{si}=1$, we have
\[
 \sum_{i=1}^{k_s}\mu_{si}=\mu_s
 \qquad(|s|<D).
\]
It follows by induction that $\sum_{|s|=j}\mu_s=1$
at every depth $j=0,\ldots,D$. Moreover, for any node $s$,
the sum of the weights $\mu_\ell$ over all leaves $\ell$
whose paths pass through $s$ equals $\mu_s$. In particular, the
weights $(\mu_\ell)_{\ell\in\mathcal L}$ are convex coefficients.
Grouping the summands first by depth and then by parent, we obtain
\begingroup
\allowdisplaybreaks[4]
\begin{align*}
 &\sum_{\ell\in\mathcal L}\mu_\ell z_\ell-z
 =\sum_{\ell\in\mathcal L}\mu_\ell
   \left(u+\frac1D\sum_{j=1}^D w_{\ell,j}\right)-(u+y)\\
 &=\left(\sum_{\ell\in\mathcal L}\mu_\ell-1\right)u
   +\frac1D\sum_{j=1}^D
   \sum_{\ell\in\mathcal L}\mu_\ell w_{\ell,j}-y\\
 &=\frac1D\sum_{j=1}^D
   \sum_{\ell\in\mathcal L}\mu_\ell w_{\ell,j}-y
 =\frac1D\sum_{j=1}^D
   \sum_{\ell\in\mathcal L}\mu_\ell(w_{\ell,j}-y)\\
 &=\frac1D\sum_{j=1}^D
   \sum_{|a|=j}
   \sum_{\substack{\ell\in\mathcal L\\\ell|j=a}}
   \mu_\ell(w_{\ell,j}-y)\\
 &=\frac1D\sum_{j=1}^D
   \sum_{|s|=j-1}
   \sum_{\substack{|a|=j\\a|(j-1)=s}}
   \sum_{\substack{\ell\in\mathcal L\\\ell|j=a}}
   \mu_\ell(w_{\ell,j}-y)\\
 &=\frac1D\sum_{j=1}^D
   \sum_{|s|=j-1}\sum_{i=1}^{k_s}
   \sum_{\substack{\ell\in\mathcal L\\\ell|j=si}}
   \mu_\ell(w_{\ell,j}-y)\\
 &=\frac1D\sum_{j=1}^D
   \sum_{|s|=j-1}\sum_{i=1}^{k_s}
   \sum_{\substack{\ell\in\mathcal L\\\ell|j=si}}
   \mu_\ell(w_{si}-y)\\
 &=\frac1D\sum_{j=1}^D
   \sum_{|s|=j-1}\sum_{i=1}^{k_s}
   \underbrace{\left(
   \sum_{\substack{\ell\in\mathcal L\\\ell|j=si}}\mu_\ell
   \right)}_{=\mu_{si}}(w_{si}-y)\\
 &=\frac1D\sum_{j=1}^D
   \sum_{|s|=j-1}\sum_{i=1}^{k_s}
   \mu_{si}(w_{si}-y)
 =\frac1D\sum_{j=1}^D
   \sum_{|s|=j-1}\sum_{i=1}^{k_s}
   \mu_s\lambda_{si}(w_{si}-y)\\
 &=\frac1D\sum_{j=1}^D
   \sum_{|s|=j-1}\mu_s
   \left(\sum_{i=1}^{k_s}\lambda_{si}w_{si}
   -\underbrace{\sum_{i=1}^{k_s}\lambda_{si}}_{=1}y\right)\\
 &=\frac1D\sum_{j=1}^D
   \sum_{|s|=j-1}\mu_s
   \left(\sum_{i=1}^{k_s}\lambda_{si}w_{si}-y\right).
\end{align*}
\endgroup
Applying the triangle inequality and \eqref{constant} gives
\begin{align*}
 p\left(\sum_{\ell\in\mathcal L}\mu_\ell z_\ell-z\right)
 &\le\frac1D\sum_{j=1}^D\sum_{|s|=j-1}\mu_s
   p\left(\sum_{i=1}^{k_s}\lambda_{si}w_{si}-y\right)\\
 &<\frac{\rho}{D}\sum_{j=1}^D\sum_{|s|=j-1}\mu_s
 =\rho<\eps.
\end{align*}
This proves condition (1).

Next, for every $h\in\mathcal H$ and every leaf $\ell$,
the choice of the neighbourhoods $U_s$ ensures that
$|h(w_{\ell,j}-y)|<\rho$ for $j=1,\ldots,D$. Hence
\begin{align*}
 |h(z_\ell)|
 &\le |h(z)|+|h(z_\ell-z)|\\
 &\le |h(z)|+\frac1D\sum_{j=1}^D
          |h(w_{\ell,j}-y)|\\
 &<|h(z)|+\rho<1.
\end{align*}
Thus every $h\in\mathcal H$ satisfies the required bound at
each of the new points $z_\ell$.

By the preservation of the values along the path to $\ell$, we
have $f_\ell(u)=f(u)$ and $f_\ell(w_{\ell,j})=t$ for each $j$.
Therefore
\[
 f_\ell(z_\ell)=f(u)+\frac1D\sum_{j=1}^Dt
 =f(u)+t=1.
\]
Also $f_\ell(x)=f(x)=q_0(x)$. It follows that
\[
 \Re h_\ell(x+z_\ell)
 =\frac{q_0(x)+1}{1+\eps},
\]
which is condition (2). In addition,
\[
 p^*(h_\ell)
 =\frac{p^*(f_\ell)}{1+\eps}
 <\frac{1+\eps/2}{1+\eps}<1.
\]
For every $g\in G$, the equality $f_\ell(g)=f(g)$ and the
inclusion $G\subseteq B_0$ yield
\[
 |h_\ell(g)|=\frac{|f(g)|}{1+\eps}
 \le\frac{1}{1+\eps}<1.
\]
We also have $|h_\ell(z_\ell)|=1/(1+\eps)<1$.

It remains to show that $|h_\ell(z_m)|<1$ for any two
distinct leaves $\ell,m\in\mathcal L$. Let
\[
 r=\min\{j\in\{1,\ldots,D\}:\ell|j\ne m|j\}.
\]
Thus the two paths coincide up to depth $r-1$ and separate
at depth $r$. We claim that
\begin{equation}\label{off}
 \begin{aligned}
 f_\ell(w_{m,j})&=t &&(j<r),\\
 |f_\ell(w_{m,r})|&\le2M,\\
 |f_\ell(w_{m,j})-f(y)|&<\rho &&(j>r).
 \end{aligned}
\end{equation}
If $j<r$, then $w_{m,j}=w_{\ell,j}$ and the required equality
holds because $f_\ell(w_{\ell,j})=t$. The estimate at depth $r$
follows from $w_{m,r}\in C$ and $p^*(f_\ell)<2$, since
\[
 |f_\ell(w_{m,r})|\le p^*(f_\ell)p(w_{m,r})\le2M.
\]

For the last estimate in \eqref{off}, fix $j>r$ and put
$a=m|(j-1)$ and $s=\ell|(j-1)$. These are distinct nodes at depth
$j-1$. Recall that at each depth we construct the children of
one node at a time.

Suppose first that we constructed the children of $a$ before those
of $s$. When we chose $w_{m,j}$, the functional $f_s$ had already
been defined, since all the functionals at depth $j-1$ were defined
before we began to choose points at depth $j$.
Since $w_{m,j}\in U_a$ and $f_s\in\mathcal F_a$, we have
\[
 |f_s(w_{m,j}-y)|<\rho.
\]
When we formed $F_s$, the point $w_{m,j}$ had already been chosen
and hence belonged to $F_s$. The functional $f_{\ell|j}$ agrees
with $f_s$ on $F_s$, and all subsequent extensions along the path
to $\ell$ preserve its values on $w_{m,j}$ and $y$. Consequently,
\[
 |f_\ell(w_{m,j})-f(y)|
 =|f_s(w_{m,j})-f_s(y)|
 <\rho.
\]
Here we used $f_s(y)=f(y)$.

Suppose instead that we constructed the children of $s$ before
those of $a$. Then $f_{\ell|j}$ had already been defined when we
chose $w_{m,j}$. Thus $f_{\ell|j}\in\mathcal F_a$ and
$w_{m,j}\in U_a$, so
\[
 |f_{\ell|j}(w_{m,j})-f_{\ell|j}(y)|<\rho.
\]
If $j<D$, we chose $w_{m,j}$ before constructing the children
of any node at depth $j$. Hence $w_{m,j}$ belongs to
the subspace $F_{\ell|j}$ and to all subspaces used in
subsequent extensions along the path to $\ell$. These
extensions preserve the value of $f_{\ell|j}$ on
$w_{m,j}$, as well as its value on $y$. If $j=D$, then
$f_\ell=f_{\ell|j}$ and there is no further extension.
In either case, since $f_{\ell|j}(y)=f(y)$, we obtain
\[
 |f_\ell(w_{m,j})-f(y)|
 =|f_{\ell|j}(w_{m,j})-f_{\ell|j}(y)|
 <\rho.
\]
This proves \eqref{off}.

Set $\theta=(r-1)/D\in[0,1]$. Using $z=u+y$ and
$t=1-f(u)$, we can write
\begin{align*}
 \theta+(1-\theta)f(z)
 &=f(u)+\theta t+(1-\theta)f(y)\\
 &=f(u)+\frac{r-1}{D}t+\frac{D-r+1}{D}f(y).
\end{align*}
On the other hand, $f_\ell(u)=f(u)$ and
\[
 f_\ell(z_m)=f(u)+\frac1D\sum_{j=1}^D f_\ell(w_{m,j}).
\]
By the first equality in \eqref{off}, the terms at
depths $j<r$ cancel when we subtract these expressions.
Consequently,
\begin{align*}
 &\left|f_\ell(z_m)-
        \bigl(\theta+(1-\theta)f(z)\bigr)\right|\\
 &\quad\le\frac1D
     \left|f_\ell(w_{m,r})-f(y)\right|
     +\frac1D\sum_{j=r+1}^D
          |f_\ell(w_{m,j})-f(y)|\\
 &\quad\le\frac{2M+|f(y)|}{D}
       +\frac{D-r}{D}\rho\\
 &\quad\le\frac{2M+|f(y)|}{D}+\rho.
\end{align*}
Since $z\in G\subseteq B_0$ and $u\in\ball\subseteq B_0$,
we have $|f(z)|\le1$, $|f(u)|\le1$ and hence
$|f(y)|=|f(z)-f(u)|\le2$. By the choices of $D$ and $\rho$,
\[
 \frac{2M+|f(y)|}{D}+\rho
 \le\frac{2M+2}{D}+\rho<\eps.
\]
Furthermore, since $\theta\in[0,1]$,
\[
 |\theta+(1-\theta)f(z)|
 \le\theta+(1-\theta)|f(z)|\le1.
\]
It follows that $|f_\ell(z_m)|<1+\eps$ and therefore
\[
 |h_\ell(z_m)|=\frac{|f_\ell(z_m)|}{1+\eps}<1.
\]

We have thus proved that
\[
 p^*(h)\le1\quad(h\in\mathcal H'),\qquad
 |h(g)|<1\quad(h\in\mathcal H',\ g\in G'),
\]
where $G'=G\cup\{z_\ell:\ell\in\mathcal L\}$ and
$\mathcal H'=\mathcal H\cup\{h_\ell:\ell\in\mathcal L\}$.
Together with conditions (1) and (2), this completes the
proof.
\end{proof}

\begin{proof}[Proof of Theorem~\ref{main}, (iv) $\Rightarrow$ (i)]
Assume (iv), and let $p$ and $C$ be as in Lemma~\ref{gain}.
Since $C$ is bounded and $p$ is equivalent to the original norm,
\[
 M=\sup_{w\in C}p(w)<\infty.
\]
By separability, we can choose a sequence $(u_n)_{n\ge 1}$ dense
in $\ball$ and a sequence $(x_j)_{j\ge 1}$ dense in $X$, both
with respect to $p$.

We shall construct a set $E\subseteq\ball+C$ containing all the
$u_n$ and take $\caconv E$ as the unit ball of the new norm.
For each $z\in E$ and each $j\ge 1$, we shall approximate $z$ by
convex combinations of points obtained from Lemma~\ref{step}
with $x=x_j$. The corresponding functionals will provide lower
bounds for the new norm.

We construct increasing sequences of finite sets
$G_n\subseteq\ball+C$ and $\mathcal H_n\subseteq X^*$, starting
with $G_0=\mathcal H_0=\varnothing$. The set $E$ will be the union
of the $G_n$. When a point $z$ first occurs, we fix a representation
$z=u+y$ with $u\in\ball$ and $y\in C$. We use this same
representation in every subsequent application of the lemma to $z$.

At the end of each stage $n$ we require
\[
 p^*(h)<1\quad(h\in\mathcal H_n),
 \qquad
 |h(g)|<1\quad(g\in G_n,\ h\in\mathcal H_n).
\]
The first inequality will allow us to add $u_{n+1}$ at the
beginning of the next stage. To obtain it, we use the functionals
constructed in the proof of Lemma~\ref{step}. In the notation of
that proof, each of them satisfies
\[
 p^*(h_\ell)
 =\frac{p^*(f_\ell)}{1+\eps}
 \le\frac{(1-\eta)^{-D}}{1+\eps}
 <\frac{1+\eps/2}{1+\eps}<1.
\]

Suppose that $G_{n-1}$ and $\mathcal H_{n-1}$ have been constructed.
We begin stage $n$ by setting
\[
 E_n=G_{n-1}\cup\{u_n\},
 \qquad \eps_n=\frac{1}{n+1}.
\]
If $u_n$ is new, we write $u_n=u_n+0$, since $0\in C$.
For every $h\in\mathcal H_{n-1}$ we have
\[
 |h(u_n)|\le p^*(h)p(u_n)\le p^*(h)<1.
\]
Thus we can use $E_n$ and $\mathcal H_{n-1}$ in Lemma~\ref{step}.
In particular, at the first stage $E_1=\{u_1\}$ and
$\mathcal H_0=\varnothing$, so there are no inequalities to check.
We apply the lemma just once at that stage, with $z=u_1$, $x=x_1$
and $\eps=1/2$.

In general, for each $z\in E_n$ we apply Lemma~\ref{step} once
with each of the vectors $x_1,\ldots,x_n$, always with
$\eps=\eps_n$. We fix the order of these applications by listing
the elements of $E_n\times\{1,\ldots,n\}$ as
\[
 (z^{(1)},j_1),\ldots,(z^{(N)},j_N),
 \qquad N=n|E_n|.
\]
The pair $(z^{(k)},j_k)$ specifies the point $z=z^{(k)}$ and
the vector $x=x_{j_k}$ for the $k$th application.

Write $G^{(k)}$ and $\mathcal H^{(k)}$ for the sets of points
and functionals, respectively, after the first $k$ applications
at this stage. We start with
\[
 G^{(0)}=E_n,\qquad \mathcal H^{(0)}=\mathcal H_{n-1}.
\]
For $k=1,\ldots,N$, we apply Lemma~\ref{step} with
\[
 G=G^{(k-1)},\qquad \mathcal H=\mathcal H^{(k-1)},\qquad
 z=z^{(k)},\qquad x=x_{j_k},\qquad \eps=\eps_n.
\]
Let $(z_{k,\ell})_{\ell\in I_k}$ and
$(h_{k,\ell})_{\ell\in I_k}$ be the points and functionals given
by this application of the lemma. We put
\[
 \begin{aligned}
 G^{(k)}
 &=G^{(k-1)}\cup\{z_{k,\ell}:\ell\in I_k\},\\
 \mathcal H^{(k)}
 &=\mathcal H^{(k-1)}\cup\{h_{k,\ell}:\ell\in I_k\}.
 \end{aligned}
\]
For each new point we keep the representation given in the proof
of the lemma. The lemma gives $|h(g)|<1$ for every
$g\in G^{(k)}$ and $h\in\mathcal H^{(k)}$. In particular, this
holds both for the old functionals on the new points and for the
new functionals on the old points. The estimate for $p^*(h_\ell)$
above gives $p^*(h)<1$ for each new functional. Thus the enlarged
sets satisfy the hypotheses needed for the next application.

After the $N$th application we set
\[
 G_n=G^{(N)},\qquad \mathcal H_n=\mathcal H^{(N)}.
\]
This completes stage $n$. Only points of $E_n$ were used as the
point $z$ in Lemma~\ref{step} at this stage. Each new point supplied
by the lemma belongs to $G_n\subseteq E_{n+1}$ and is therefore
used as $z$ for the first time at stage $n+1$.

Now put
\[
 E=\bigcup_{n\ge 1}G_n,\qquad
 \mathcal H_\infty=\bigcup_{n\ge 1}\mathcal H_n,\qquad
 B=\caconv E.
\]
Fix $z\in E$ and $j\ge 1$, and choose $m$ such that $z\in G_m$.
For every $n\ge\max\{m+1,j\}$ we have
\[
 z\in G_m\subseteq G_{n-1}\subseteq E_n,\qquad j\le n.
\]
Thus at every such stage we applied Lemma~\ref{step} to $z$ with
$x=x_j$ and $\eps=\eps_n$, where $\eps_n\to 0$.

Since $u_n\in G_n$ for every $n$ and $(u_n)$ is dense in $\ball$,
we have $\ball\subseteq B$. On the other hand, each $z\in E$
has the form $z=u+y$ with $u\in\ball$ and $y\in C$, so
$p(z)\le p(u)+p(y)\le 1+M$. As $(1+M)\ball$ is closed and
absolutely convex, it contains $B$. Hence
\[
 \ball\subseteq B\subseteq(1+M)\ball.
\]
It follows that the Minkowski functional
\[
 q(v)=\inf\{t>0:v\in tB\}\qquad(v\in X)
\]
is a norm with closed unit ball $B$ and satisfies
\[
 \frac{p(v)}{1+M}\le q(v)\le p(v)\qquad(v\in X).
\]
In particular, $q$ is equivalent to the original norm.

Fix $h\in\mathcal H_\infty$. For each $g\in E$ we can choose $n$
large enough that $h\in\mathcal H_n$ and $g\in G_n$, since both
sequences of sets are increasing. Thus $|h(g)|<1$ for every
$g\in E$. The set $\{v\in X:|h(v)|\le 1\}$ is closed and absolutely
convex, so it contains $B$. We conclude that
\[
 q^*(h)=\sup_{v\in B}|h(v)|\le 1
 \qquad(h\in\mathcal H_\infty).
\]

Consider an application of Lemma~\ref{step} at stage $n$ with
$x=x_j$. Let $G$ be the set of points immediately before this
application, and denote the resulting points and functionals
by $z_\ell$ and $h_\ell$, respectively. The norm $q_0$ in the
lemma has unit ball
\[
 B_0=\caconv(\ball\cup G)\subseteq B,
\]
because $\ball\subseteq B$ and $G\subseteq E$. Hence $q\le q_0$.
Since $q^*(h_\ell)\le 1$, Lemma~\ref{step}(2) gives, for every
index $\ell$,
\begin{equation}\label{eq:iv-i-lower-bound}
 q(x_j+z_\ell)
 \ge \Re h_\ell(x_j+z_\ell)
 =\frac{q_0(x_j)+1}{1+\eps_n}
 \ge\frac{q(x_j)+1}{1+\eps_n}.
\end{equation}

It remains to verify \eqref{geometric} for $q$. Fix a slice
\[
 S=\{v\in B:\Re h(v)>\alpha\}
 \qquad(h\in X^*,\ \alpha\in\mathbb R).
\]
Since $B$ is the closed absolutely convex hull of $E$, we have
\[
 B=\overline{\conv}\{\lambda z:z\in E,\ \lambda\in\T\}.
\]
Consequently, there exist $z\in E$ and $\lambda\in\T$ such that
$\lambda z\in S$. Otherwise the closed convex half-space
$\{v\in X:\Re h(v)\le\alpha\}$ would contain every $\lambda z$
and hence all of $B$, contradicting $S\ne\varnothing$.

With $z$ and $\lambda$ fixed, we first show that
\[
 \sup_{y\in S}q(\lambda x_j+y)=q(x_j)+1
 \qquad(j\ge 1).
\]
To this end, fix $j$. At every sufficiently large stage $n$
we applied Lemma~\ref{step} to $z$ with $x=x_j$.
Denote the points obtained in that application by
$(z_{n,\ell})_{\ell\in I_n}$. By Lemma~\ref{step}(1), there are
coefficients $a_{n,\ell}\ge 0$ with
$\sum_{\ell\in I_n}a_{n,\ell}=1$ such that
\[
 v_n=\sum_{\ell\in I_n}a_{n,\ell}z_{n,\ell},
 \qquad p(v_n-z)<\eps_n.
\]
Since $\eps_n\to 0$ and $h$ is continuous, we obtain
\[
 \sum_{\ell\in I_n}a_{n,\ell}\Re h(\lambda z_{n,\ell})
 =\Re h(\lambda v_n)
 \longrightarrow \Re h(\lambda z)>\alpha.
\]
For all sufficiently large $n$, this weighted average exceeds
$\alpha$. If $\Re h(\lambda z_{n,\ell})\le\alpha$ for every
$\ell\in I_n$, the average would be at most $\alpha$.
We can therefore choose $\ell_n\in I_n$ with
$\Re h(\lambda z_{n,\ell_n})>\alpha$. Since $z_{n,\ell_n}\in E$
and $B$ is absolutely convex, we have
\[
 y_n=\lambda z_{n,\ell_n}\in S.
\]
The estimate \eqref{eq:iv-i-lower-bound} holds for every
$z_{n,\ell}$ with $\ell\in I_n$, in particular for $z_{n,\ell_n}$.
Hence
\[
 \sup_{y\in S}q(\lambda x_j+y)
 \ge q(\lambda x_j+y_n)
 =q(x_j+z_{n,\ell_n})
 \ge\frac{q(x_j)+1}{1+\eps_n}.
\]
Letting $n\to\infty$ gives the desired lower bound $q(x_j)+1$.
The reverse inequality follows from the triangle inequality,
since $q(y)\le 1$ for every $y\in S$.

Finally, let $x\in X$ with $q(x)=1$. The sequence $(\lambda x_j)$
is dense in $X$ with respect to $q$, since $|\lambda|=1$ and $q$ is equivalent
to $p$. Given $\gamma>0$, choose $j$ with
$q(x-\lambda x_j)<\gamma$. Then
$q(x_j)=q(\lambda x_j)>1-\gamma$, and
\begin{align*}
 \sup_{y\in S}q(x+y)
 &\ge \sup_{y\in S}q(\lambda x_j+y)-q(x-\lambda x_j)\\
 &=q(x_j)+1-q(x-\lambda x_j)\\
 &>2-2\gamma.
\end{align*}
Since $\gamma>0$ was arbitrary and $q(x+y)\le 2$ for every
$y\in S$, we conclude that $\sup_{y\in S}q(x+y)=2$.
Thus \eqref{geometric} holds for every slice of $B$ and every
$x$ with $q(x)=1$, so $(X,q)$ has the Daugavet property.
\end{proof}

\section{Further consequences}\label{sec:consequences}

The following criterion for direct sums uses the fact that the sets
in Theorem~\ref{main}(iv) need not be convex.

\begin{corollary}\label{sums}
Let $X$ be a finite direct sum of separable Banach spaces, or the
$\ell_p$-sum $(1\le p<\infty)$ or $c_0$-sum of a sequence of separable
Banach spaces. Then $X$ admits a Daugavet renorming if and only if
at least one summand does.
\end{corollary}

\begin{proof}
If one summand admits a Daugavet renorming, then so does $X$ by
Corollary~\ref{up}. Conversely, suppose that no summand admits
a Daugavet renorming. We show that condition~(iv) of
Theorem~\ref{main} fails for $X$. Let $A\subset X$ and
$K\subset X^*$ be nonempty bounded sets, and fix $\eps>0$.
We seek a nonempty relatively weakly open subset $U$ of $A$ and
a nonempty relatively weak$^*$ open subset $V$ of $K$ such that
$\diam\{f(a):a\in U,\ f\in V\}<\eps$.

Suppose first that there are $m$ summands. Project $A$ onto the
first summand and restrict the functionals in $K$ to that summand.
Since~(iv) fails for the first summand, the pairing on these two
images has diameter less than $\eps/m$ on the product of a nonempty
relatively weakly open set and a nonempty relatively weak$^*$ open
set. The coordinate projection is weakly continuous, and the
restriction map is weak$^*$ continuous. The two inverse images
are therefore nonempty and relatively open in $A$ and $K$ in the
respective topologies. On their product, the first coordinate
pairing has diameter less than $\eps/m$.

Repeat this argument for each successive summand, using at each
step the two subsets obtained at the preceding step. The estimates
for the earlier coordinates remain valid on the smaller sets.
On the final product $U\times V$, the diameter of the pairing is
bounded above by the sum of the $m$ coordinate diameters and is
therefore less than $\eps$.

For an $\ell_p$-sum, let $R=\sup_{a\in A}\|a\|$ and denote by $P_N$
the projection onto the first $N$ coordinates. For any $\rho>0$,
the set
\[
 \{a\in A:\|P_Na\|^p>R^p-\rho^p\}
\]
is relatively weakly open in $A$ and is nonempty for some $N$.
Every $a$ in this set satisfies $\|a-P_Na\|<\rho$. For a $c_0$-sum,
apply the same argument to $K$ in the dual $\ell_1$-sum, using
the fact that the norm of the first $N$ coordinates of $f$ is a
weak$^*$ lower semicontinuous function of $f$.

In either case, boundedness of the other set allows us to choose
$\rho$ so small that the contribution of the coordinates beyond
$N$ to $f(a)$ has modulus less than $\eps/4$ throughout the
resulting product. Apply the finite case to the first $N$ coordinates with
$\eps/2$ in place of $\eps$ and take inverse images as above.
The diameter of the full pairing on this smaller product is less
than $\eps/2+2(\eps/4)=\eps$, as required.
\end{proof}

\begin{proof}[Proof of Corollary~\ref{gap}]
We include the standard selection argument for completeness.
We first show that for every $x\in S_X$, every slice $S$ of $B_X$
and every $0<\gamma<c$, there are a slice $S'\subseteq S$ of $B_X$
and a functional $g\in S_{X^*}$ such that
\begin{equation}\label{subslice}
 \Re g(x)>1-\gamma,\qquad
 \Re g(w)>c-\gamma\quad(w\in S').
\end{equation}
Choose $h\in S_{X^*}$ and $\alpha>0$ such that
$\{w\in B_X:\Re h(w)>1-\alpha\}\subseteq S$.
Fix $0<\lambda<\alpha$ and choose $R>0$ so large that
\[
 \frac1R<\min\{\gamma,\lambda\gamma/4\}.
\]
Applying \eqref{ineq} to $T=R h\otimes x$, we find $v\in B_X$
with $\|v+Rh(v)x\|>R+c-\gamma/4$.
Multiplying $v$ by a scalar of modulus one leaves this norm
unchanged, so we may assume that $a=h(v)\ge 0$. Choose
$g\in S_{X^*}$ with $g(v+Ra x)=\|v+Ra x\|$. Then
\[
 \Re g(v)+Ra\Re g(x)>R+c-\gamma/4.
\]
Since $\Re g(v)\le 1$ and $a\Re g(x)\le 1$, it follows that
\[
 \Re g(v)>c-\gamma/4,\qquad
 a\Re g(x)>1-\frac{1-c+\gamma/4}{R}>1-\frac1R.
\]
In particular, both $a$ and $\Re g(x)$ exceed $1-1/R$.

Now put
\[
 S'=\{w\in B_X:\Re(h+\lambda g)(w)>1+\lambda(c-\gamma)\}.
\]
This set contains $v$, since
\[
 \Re(h+\lambda g)(v)
 >1-\frac1R+\lambda(c-\gamma/4)
 >1+\lambda(c-\gamma).
\]
For $w\in S'$, the bound $\Re g(w)\le 1$ gives
\[
 \Re h(w)>1-\lambda(1-c+\gamma)>1-\alpha,
\]
while $\Re h(w)\le 1$ gives $\Re g(w)>c-\gamma$.
Thus $S'\subseteq S$, and \eqref{subslice} follows.

Let $F\subseteq X$ be a finite-dimensional subspace and
$0<\eta<1$. We claim that every slice $S$ of $B_X$ contains
a point $w$ such that
\begin{equation}\label{gap-selection}
 \|v+t w\|\ge (1-\eta)(\|v\|+c|t|)
 \qquad(v\in F,\ t\in\K).
\end{equation}
Choose a finite $\eta/3$-net $x_1,\ldots,x_m$ in $S_F$ and set
$\gamma=c\eta/3$. Starting with $S_0=S$, apply \eqref{subslice}
to $x_i$ and $S_{i-1}$ for $i=1,\ldots,m$. This gives slices
$S_i\subseteq S_{i-1}$ and functionals $g_i\in S_{X^*}$ with
\[
 \Re g_i(x_i)>1-\gamma,\qquad
 \Re g_i(w)>c-\gamma\quad(w\in S_i).
\]
Fix $w\in S_m$. For each $e\in S_F$, choose $i$ with
$\|e-x_i\|\le\eta/3$. Since $w\in S_i$, we have
\[
 \Re g_i(e)>1-\gamma-\eta/3>1-\eta,\qquad
 \Re g_i(w)>c(1-\eta).
\]
Evaluating $g_i$ on $r e+w$ gives
$\|r e+w\|\ge(1-\eta)(r+c)$ for all $r\ge 0$.
Hence $\|v+w\|\ge(1-\eta)(\|v\|+c)$ for every $v\in F$.
For $t\ne 0$, apply this inequality to $v/t$ and multiply by $|t|$.
This proves \eqref{gap-selection}, the case $t=0$ being immediate.

We next show that $w$ in \eqref{gap-selection} can be chosen in
any nonempty relatively weakly open subset $U$ of $B_X$.
By Lemma~\ref{bourgain}, there are slices $S_1,\ldots,S_k$ of
$B_X$ and positive numbers $\lambda_1,\ldots,\lambda_k$ with
$\sum_{i=1}^k\lambda_i=1$ such that
\[
 \sum_{i=1}^k\lambda_i S_i\subseteq U.
\]
Choose $0<\eta'<1$ with $(1-\eta')^k>1-\eta$.
For $i=1,\ldots,k$, choose $w_i\in S_i$ satisfying
\eqref{gap-selection} with $\eta'$ in place of $\eta$ and
$F+\operatorname{span}\{w_1,\ldots,w_{i-1}\}$ in place of $F$.
Put $w=\sum_{i=1}^k\lambda_i w_i\in U$. For fixed $v\in F$ and
$t\in\K$, write
\[
 v_0=v,\qquad v_i=v+t\sum_{j=1}^i\lambda_j w_j
 \quad(1\le i\le k).
\]
The choice of $w_i$ gives
$\|v_i\|\ge(1-\eta')(\|v_{i-1}\|+c\lambda_i|t|)$.
Iterating this inequality, we obtain
\begin{align*}
 \|v+t w\|=\|v_k\|
 &\ge (1-\eta')^k\|v\|
   +c|t|\sum_{i=1}^k(1-\eta')^{k-i+1}\lambda_i\\
 &\ge (1-\eta')^k(\|v\|+c|t|)\\
 &\ge (1-\eta)(\|v\|+c|t|).
\end{align*}

We now adapt the proof of the implication (iv) $\Rightarrow$ (i)
in Theorem~\ref{main} to obtain a unit ball between $cB_X$ and
$B_X$. Set
\[
 p(v)=c^{-1}\|v\|,\qquad \ball=cB_X,\qquad C=B_X.
\]
Dividing \eqref{gap-selection} by $c$, we see that the set
\[
 E_1(F,\eta)=
 \{w\in C:p(v+b w)\ge(1-\eta)(p(v)+|b|)
             \text{ for all }v\in F,\ b\in\K\}
\]
is weakly dense in $C$. Thus, for each $y\in C$ and each
relatively weak neighbourhood $U$ of $y$ in $C$, the point $y$
lies in the weak closure of $U\cap E_1(F,\eta)$. By Hahn--Banach
separation,
\[
 y\in\overline{\conv}\bigl(U\cap E_1(F,\eta)\bigr),
\]
where the closure is taken in norm.

We need the following version of Lemma~\ref{step}. If
$G\subseteq B_X$, we can choose all the new points $z_\ell$
in $B_X$, keeping the hypotheses on $\mathcal H$ and both
conclusions of the lemma unchanged.

To prove this, fix $z\in G$, $x\in X$ and $0<\eps<1$ as in
Lemma~\ref{step}. Write $z=0+z$, so that $u=0$ and $y=z$ in
the proof of that lemma. The value to be prescribed at each
new point of the tree is now $t=1-f(u)=1$. At each node $s$
of depth less than $D$, write $F=F_s$ and $U=U_s$ in the notation
of that proof. Use the preceding closure statement in place of
Lemma~\ref{list} to choose the points
$w_{si}\in U\cap E_1(F,\eta)$ and the convex coefficients
$\lambda_{si}$ so that
\[
 p\left(\sum_i\lambda_{si}w_{si}-z\right)<\rho.
\]
The defining inequality for $E_1(F,\eta)$ implies $w_{si}\notin F$.
We may therefore define a linear functional on $F+\K w_{si}$ by
\[
 v+bw_{si}\longmapsto f_s(v)+b
 \qquad(v\in F,\ b\in\K).
\]
Since
\begin{align*}
 |f_s(v)+b|
 &\le \max\{p^*(f_s),1\}\bigl(p(v)+|b|\bigr)\\
 &\le (1-\eta)^{-1}\max\{p^*(f_s),1\}\,p(v+bw_{si}),
\end{align*}
the Hahn--Banach extensions satisfy the same bounds as in the
proof of Lemma~\ref{step}. For each leaf $\ell$, set
$h_\ell=f_\ell/(1+\eps)$. Then
\[
 z_\ell=\frac1D\sum_{j=1}^D w_{\ell,j}\in B_X,\qquad
 f_\ell(z_\ell)=1,\qquad
 p^*(h_\ell)=\frac{p^*(f_\ell)}{1+\eps}<1.
\]
Here $z_\ell\in B_X$ by convexity, and $f_\ell(z_\ell)=1$ because
$f_\ell(w_{\ell,j})=1$ for each $j$. The estimates for the convex
combination of the $z_\ell$ and for the functionals in $\mathcal H$
are unchanged. For distinct leaves $\ell$ and $m$, the argument
giving \eqref{off} applies with $t=1$ and $y=z$, since the rules
for choosing $F$ and $U$ are unchanged. If the paths first
differ at depth $r$ and $\theta=(r-1)/D$, we obtain
\[
 \bigl|f_\ell(z_m)-\bigl(\theta+(1-\theta)f(z)\bigr)\bigr|
 \le \frac{2/c+1}{D}+\rho<\eps,
\]
where we used $\sup_{w\in C}p(w)=1/c$ and $|f(z)|\le 1$.
Thus $|h_\ell(z_m)|<1$. Since $f_\ell$ agrees with $f$ on $x$,
we also have
\[
 \Re h_\ell(x+z_\ell)=\frac{q_0(x)+1}{1+\eps}.
\]
This proves the stated version of Lemma~\ref{step}.

Choose a sequence $(u_n)$ dense in $cB_X$ and a sequence $(x_j)$
dense in $X$. Repeat the induction in the proof of the implication
(iv) $\Rightarrow$ (i) in Theorem~\ref{main}, using the version of
Lemma~\ref{step} just proved. At stage $n$ we adjoin $u_n$ with
the representation
$0+u_n$. This is possible since every previously chosen functional
$h$ satisfies $|h(u_n)|\le p^*(h)<1$. Each new point $z$ obtained
from the lemma belongs to $B_X$ and is again written as $0+z$.

Let $E$ be the set of all points chosen in this construction.
Since $E$ contains every $u_n$ and is contained in $B_X$, we have
\[
 cB_X\subseteq B:=\caconv E\subseteq B_X.
\]
The Minkowski functional $q$ of $B$ therefore satisfies
$\|x\|\le q(x)\le c^{-1}\|x\|$ for all $x\in X$.

To verify the Daugavet property, fix a slice $S$ of $B$.
Since $B=\overline{\conv}\{\lambda z:z\in E,\ \lambda\in\T\}$,
we can choose $z\in E$ and $\lambda\in\T$ with $\lambda z\in S$.
Fix $j\ge 1$. At every sufficiently large stage $n$, we applied
the lemma to $z$ with $x=x_j$ and $\eps_n=1/(n+1)$.
Denote the resulting points by $(z_{n,\ell})_{\ell\in I_n}$.
By the first conclusion of the lemma, some convex combination
$v_n$ of these points satisfies $p(v_n-z)<\eps_n$.
By the second conclusion, for every $\ell\in I_n$,
\[
 q(x_j+z_{n,\ell})\ge\frac{q(x_j)+1}{1+\eps_n}.
\]
Indeed, every functional chosen in the induction has modulus
at most one on $B$, and each intermediate ball $B_0$ is
contained in $B$.

Since $\lambda v_n\to\lambda z\in S$, we have $\lambda v_n\in S$
for all sufficiently large $n$. As $B\setminus S$ is convex,
at least one of the points $\lambda z_{n,\ell}$ must belong to $S$.
For this index,
\[
 \sup_{y\in S}q(\lambda x_j+y)
 \ge q(\lambda x_j+\lambda z_{n,\ell})
 =q(x_j+z_{n,\ell})
 \ge\frac{q(x_j)+1}{1+\eps_n}.
\]
Letting $n\to\infty$ gives the lower bound $q(x_j)+1$.
The reverse inequality follows from the triangle inequality,
since $q(y)\le1$ for every $y\in S$. Thus
$\sup_{y\in S}q(\lambda x_j+y)=q(x_j)+1$.
Since $(\lambda x_j)$ is dense in $X$ and the map
$x\mapsto\sup_{y\in S}q(x+y)$ is $1$-Lipschitz with respect to $q$,
we obtain $\sup_{y\in S}q(x+y)=q(x)+1$ for every $x\in X$.
The conclusion follows from \eqref{geometric}.
\end{proof}

\section*{Acknowledgements}
The mathematical content of this paper, including all results and proofs, was generated by GPT-Astra 6.3. The author's contribution was limited to reviewing and verifying the mathematical arguments, as well as editing and organizing the manuscript to improve its clarity and readability. The author made no original mathematical contribution to this work and takes full responsibility for its mathematical content and any remaining errors.

\end{document}